\documentclass[11pt,a4paper]{article}
\usepackage[margin=25mm]{geometry}
\usepackage{amsmath,amssymb,amsthm,microtype}
\usepackage{mathtools}
\usepackage{orcidlink}
\usepackage{authblk}
\usepackage{hyperref}
\hypersetup{
    colorlinks = true,
    allcolors = black,
    pdftitle = {A sharp order bound for triangle-free graphs via heat flow},
}
\newtheorem{theorem}{Theorem}[section]
\newtheorem{lemma}{Lemma}[section]
\newtheorem{definition}{Definition}[section]

\newcommand{\eq}[1]{\eqref{#1}}
\usepackage{indentfirst} % 强制第一段也缩进
\allowdisplaybreaks[1]
\AtBeginDocument{\setlength{\abovedisplayskip}{8pt plus 2pt minus 2pt}
\setlength{\belowdisplayskip}{8pt plus 2pt minus 2pt}}
\title{\vspace{-2em}A sharp volume estimate for triangle-free graphs with positive Lin-Lu-Yau curvature}

\author{Zhe You\footnote{email: y30231280@mail.ecust.edu.cn}}%~\orcidlink{0009-0006-9769-5372}}

\affil{School of Mathematics, East China University of Science and Technology}
\date{}
\begin{document}
\maketitle
\begin{abstract}

We establish the sharp volume bound $|V(G)|\le 2^{2/\kappa}$
for connected triangle-free graphs with Lin--Lu--Yau curvature
bounded below by $\kappa>0$ via heat kernel comparison.
Equality holds if and only if $G\cong Q_d$ and $\kappa=2/d$ for some positive integer $d$, where $Q_d$ is $d$-dimensional hypercube. 
This confirms a conjecture of Gamlath, Liu, Lu and Yuan.
\end{abstract}

\section{Introduction}
For a closed Riemannian manifold \((M^n,g)\) with \(n \ge 2\) and \(\operatorname{Ric}_M \ge (n-1)g\), 
the classical Bishop--Gromov volume comparison theorem asserts that the ratio of the volume of a geodesic ball to that of a ball of the same radius in the unit sphere $\mathbb S^n$ is nonincreasing in the radius.
In particular, 
$$\operatorname{Vol}(M)\le\operatorname{Vol}(\mathbb S^n)$$ with equality if and only if $M$ is isometric to $\mathbb S^n$~\cite{Wei}.
In the discrete setting, the hypercube \(Q_d\) can be regarded as an analogue of the round sphere. 
%Hypercube graphs are fundamental structures in geometry, probability theory, and graph theory [9, 4, 11].

%The sharp volume bound on graphs and its equality case admit a geometric interpretation in terms of maximal volume rigidity.
%On a complete connected Riemannian manifold $(M^m,g)$ with $m\ge2$ and $\operatorname{Ric}_M\ge(m-1)g$, the
However, we cannot establish the corresponding volume comparison theorem on graphs, even for trees.
It is the main difficulty to consider the volume estimate and its rigidity on graphs.

Let $G = (V, E)$ be a simple graph.
The curvature notion $\kappa_{LLY}(x,y)$, introduced by Lin, Lu and Yau \cite{LLY} based on Ollivier's coarse Ricci curvature notion \cite{O09}, is defined on any two distinct vertices $x,y$ of  $G$.
Gamlath, Liu, Lu and Yuan~\cite{GLLY} proved the following volume bound for graphs containing neither triangles nor pentagons .
\begin{theorem}[\cite{GLLY}]\label{C3C5}
Suppose $G$ is a simple connected graph containing no $C_3$ or $C_5$ as a subgraph.
If for every edge $xy$ in $G$, $\kappa_{{LLY}}(x,y)\ge\kappa>0$, then
\[
 |V(G)|\le 2^{2/\kappa}.
\]
Equality holds if and only if $G\cong Q_d$ and $\kappa=\frac{2}{d}$ for some positive integer $d$.
\end{theorem}

They further conjectured the same result for triangle-free graphs. 
Lin and You~\cite{Lin-You} considered a similar problem on $C_4$-free graphs.
Actually, they gave a full characterization of $C_4$-free graphs with positive Lin-Lu-Yau curvature.
The volume bounds on other special graph classes have also been studied~\cite{LLW, BOSWY24, planar, CLLY, BLS, Song}.
Recently, motivated by Gamlath, Liu, Lu and Yuan's result, Ding, Liu and Zhou~\cite{DLZ} established  a volume bound for weighted graphs with positive Bakry--\'Emery curvature~\cite{BE, LY} through entropy estimates for the heat flow and characterized the equality case.

In this paper, we prove Gamlath, Liu, Lu and Yuan's conjecture.

\begin{theorem}\label{main}
Let $G$ be a connected $C_3$-free graph. 
If $\kappa_{{LLY}}(x,y)\ge\kappa>0$ on every edge, then
\[
 |V(G)|\le 2^{2/\kappa}.
\]
Equality holds if and only if $G\cong Q_d$ and $\kappa=2/d$
for a positive integer $d$.
\end{theorem}

Our proof is based on a heat kernel comparison with the hypercube.

Throughout the paper, we use the following notation. 
Let $G=(V,E)$ be a simple finite graph.
Denote by $\overline{G}$ the complement graph of $G$.
For any $x\in V$, let $N(x)$ be the set of neighbors of $x$ and let $d_x:=|N(x)|$ be its degree. 
We use $\delta$ to denote the minimum degree and use $\bar d$ to denote the average degree.
For any two vertices $x$ and $y$, we denote the distance between them by $d(x,y)$.

\section{Preliminaries}
%\subsection{Lin--Lu--Yau curvature}
Before we introduce the Lin--Lu--Yau curvature, we recall the definition of Wasserstein distance first.
\begin{definition}[Wasserstein distance]
     Let $G=(V,E)$ be a locally finite graph, $\mu_1$ and $\mu_2$ be two probability measures on $G$. The {\it Wasserstein distance} $W(\mu_1, \mu_2)$ between $\mu_1$ and $\mu_2$ is defined as
     \begin{align}\label{defi}
         W(\mu_1,\mu_2)=\inf_{\pi}\sum_{u\in V}\sum_{v\in V}d(u,v)\pi(u,v),
     \end{align}
     where the infimum is taken over all the mappings $\pi: V\times V\to [0,1]$ satisfying
     $$\mu_1(u)=\sum\limits_{v\in V}\pi(u,v) \text{ for any}\ u\in V$$
     and
     $$\mu_2(v)=\sum\limits_{u\in V}\pi(u,v) \text{ for any}\ v\in V.$$ 
     Such a mapping is called a {\it transport plan} from $\mu_1$ to $\mu_2$. 
     A transport plan that attains the infimum in \eqref{defi} is called {\it optimal}.
     %We call a transport plan {\it simple} if, for each vertex $u\in V$, we have
     %$$\pi(u,u)=\min\{ \mu_1(u), \mu_2(u)\}.$$
\end{definition}
  %  By the Kantorovich duality theorem, the Wasserstein distance has the following equivalent form:
%$$W(\mu_1, \mu_2)=\sup _f \sum_{x \in V} f(x)[\mu_1(x)-\mu_2(x)],$$
%where the supremum is taken over all $1$-Lipschitz functions $f$, which mean \[|f(x)-f(y)|\leq d(x,y), \quad \forall\,x,y\in V(G).\]
 Here, for a given idleness parameter $p\in [0,1]$, we consider the particular measure around a vertex $x\in V$ as follows:
    \[\mu_x^p(y)=\left\{
                    \begin{array}{ll}
                      p, & \hbox{if $y=x$;} \\
                      \frac{1-p}{d_x}, & \hbox{if $xy\in E$;} \\
                      0, & \hbox{otherwise.}
                    \end{array}
                  \right.
     \]
     
   Based on the probability measure above, two kinds of Ricci curvature on graphs are defined as follows.
\begin{definition}[$p$-Ollivier curvature and Lin--Lu--Yau curvature] 
Let $G=(V,E)$ be a locally finite graph. 
For any vertices $x\neq y\in V(G)$, the {\it $p$-Ollivier curvature} $\kappa_p(x,y)$, $p\in [0,1]$, is defined as
     \[\kappa_p(x,y)=1-\frac{W(\mu_x^p,\mu_y^p)}{d(x,y)}.\]
The {\it Lin--Lu--Yau curvature} $\kappa_{LLY}(x,y)$ is defined as
     \[\kappa_{LLY}(x,y)=\lim_{p\to 1}\frac{\kappa_p(x,y)}{1-p}.\]
\end{definition}
%The ratio $\kappa_p(x,y)/(1-p)$ is constant when $p$ is large enough. 
%It was proved in \cite{BCLMP18} and is shown as follows.
%\begin{theorem}[\cite{BCLMP18}]\label{eq:bourne}
   %Let $G$ be a locally finite graph and let $xy$ be an edge with %$d_x \geq d_y$. Then the map $p \mapsto \kappa_p(x, y)$ is
   %linear over $\left[\frac{1}{d_x+1}, 1\right]$.
%\end{theorem}
% Indeed, it was proved in \cite{BCLMP18} that 
% \begin{equation}\label{eq:bourne}
%     \kappa_{LLY}(x,y)=\frac{\kappa_p(x,y)}{1-p} \,\,\text{for any $p \in \left[\frac{1}{\max\{d_x,d_y\}+1},1\right]$}.
% \end{equation}

For any locally finite graph $G$, the  normalized graph Laplacian $\Delta$ is defined as
$$\Delta f(x):=\frac{1}{d_x} \sum_{y: xy\in E(G)}(f(y)-f(x)), \text{ for any $f: V(G)\to \mathbb{R}$ and any $x\in V(G)$}.$$
Denote the set of all 1-Lipschitz functions $f$ by $Lip(1)$, i.e.,
\begin{align*}
    |f(x) - f(y)| \leq d(x,y), \quad \forall\,x,y\in V(G).
\end{align*}
There is another limit-free formulation of Lin--Lu--Yau curvature, which was given by M\"{u}nch and Wojciechowski~\cite{MW}. 
%The following identity is proved via a reformulation of the Kantorovich duality for Wasserstein distance.
\begin{theorem}[Curvature via the Laplacian {\cite[Corollary 2.2]{MW}}]\label{Curvature via the Laplacian}
    Let $G$ be a locally finite graph and let $xy$ be an edge. 
    Then
    $$\kappa_{LLY}(x, y)=\inf _{\substack{f:N(x)\cup N(y)\to \mathbb{R}\\f \in Lip(1) \\ f(y)-f(x)=1}} \left(\Delta f(x)-\Delta f(y)\right).$$
\end{theorem}

Then we recall the Bonnet-Myers type theorem.
\begin{theorem}[{\cite[Theorem 4.1]{LLY}}]\label{Bonnet-Myers}
    For any \(x, y \in V(G)\), if \(\kappa_{LLY}(x, y) > 0\), then
    \[
    d(x, y) \le \left\lfloor \frac{2}{\kappa_{LLY}(x, y)} \right\rfloor .
    \]
    Moreover, if for any edge \(xy\), \(\kappa_{LLY}(x, y) \ge \kappa > 0\), then the diameter of graph \(G\) is bounded as follows:
    \[
    \mathrm{diam}(G) \le \frac{2}{\kappa} .
    \]
\end{theorem}

The following theorem is useful in our proof.

\begin{theorem}[{\cite[Theorem 3.1]{Hehl2025}}]\label{orig-common-neighbors}
 Let $G$ be a locally finite graph and let $xy$ be an edge.
 Then
\begin{equation*}
\kappa_{LLY}(x,y)\le\frac{|N(x)\cap N(y)|+2}{\max\{d_x,d_y\}}.
\end{equation*}
\end{theorem}

\section{Proof}
%of Theorem~\ref{main}}

Fix $o\in V(G)$ and let $S_i=\{x:d(o,x)=i\}$, with $S_{-1}=\varnothing$.
As in \cite{GLLY},  write
\begin{align*}
    \Gamma_u^-(x)&=\{z\in N(x):d(u,z)=d(u,x)-1\},\\
    \Gamma_u^0(x)&=\{z\in N(x):d(u,z)=d(u,x)\},\\
    \Gamma_u^+(x)&=\{z\in N(x):d(u,z)=d(u,x)+1\}.
\end{align*}
For $A\subseteq S_i$, let
\[
           T(A)=\{y\in S_{i+1}:\Gamma_o^-(y)\subseteq A\}.
\]
%Thus $y\in T(A)$ precisely when every shortest path from $o$ to $y$ enters $y$ from $A$. The following test is related to the distance functions used in \cite[Section~3]{BCH}.
For triangle-free graphs, we have the following lemma based on $T$.
\begin{lemma}\label{drop}
Let $G$ be a connected $C_3$-free graph.
Suppose that $\kappa_{{LLY}}(x,y)\ge\kappa>0$ for edge $xy$.
Let $x\in S_i$, $C\subseteq S_{i+1}$ and $y\in N(x)\cap C$. 
Then
\begin{equation*}%\label{local}
 \frac{|N(y)\cap T(C)|-|\Gamma_o^-(y)|}{d_y}
 \le \frac{|N(x)\cap C|-|\Gamma_o^-(x)|}{d_x}-\kappa .
\end{equation*}
\end{lemma}

\begin{proof}
Define $f:N(x)\cup N(y)\to\mathbb Z$ by
\[
 f(z)=
 \begin{cases}
 -1,&z\in N(x)\cap S_{i-1},\\[2pt]
  0,&z\in\bigl(N(x)\setminus(S_{i-1}\cup C)\bigr)
                          \cup\bigl(N(y)\cap S_i\bigr),\\[2pt]
  1,&z\in\bigl(N(x)\cap C\bigr)
                          \cup\bigl(N(y)\setminus(S_i\cup T(C))\bigr),\\[2pt]
  2,&z\in N(y)\cap T(C).
 \end{cases}
\]
Since $G$ is triangle-free, $N(x)\cap N(y)=\varnothing$.
Hence $f$ is well defined, with $f(x)=0$ and $f(y)=1$.
Two distinct vertices of the same neighborhood are at distance two, and their values differ by at most two.
Now let $u\in N(x)$ and $v\in N(y)$. 
If $|f(u)-f(v)|>1$, there are only three possible pairs of values. 
For $(-1,1)$ and $(-1,2)$, we have $u\in S_{i-1}$, while $d(o,v)\ge i+1$ and $d(o,v)=i+2$, respectively. 
In either case
\[
d(u,v)\ge d(o,v)-d(o,u)\ge f(v)-f(u).
\]
For $(0,2)$, we have $v\in T(C)\subseteq S_{i+2}$ and $u\in S_i\cup(S_{i+1}\setminus C)$. 
If $u\in S_i$, the sphere indices give $d(u,v)\ge2$. 
If $u\in S_{i+1}\setminus C$, then  $d(u,v)\ge2$ since $N(v)\cap S_{i+1}\subseteq C$. 
%Hence $u$ and $v$ cannot be adjacent, so again $d(u,v)\ge2$. 
Combining all the cases, $f$ is $1$-Lipschitz.

By Theorem~\ref{Curvature via the Laplacian}, we have 
\begin{align*}
    \Delta f(x)-\Delta f(y)&=\frac1{d_x}\sum_{z\in N(x)} f(z)  -\frac1{d_y}\sum_{z\in N(y)}(f(z)-1) \\
    &=\frac{|N(x)\cap C|-|\Gamma_o^-(x)|}{d_x}-\frac{|N(y)\cap T(C)|-|\Gamma_o^-(y)|}{d_y}\geq \kappa. \qedhere
\end{align*}
\end{proof}

%\subsection{Comparison with the hypercube heat kernel}
Motivated by the extremal graph, we first consider the heat kernel  comparison with the hypercube.

For any $u,v\in V(G)$, $\kappa>0$ and $t>0$, define
\[
K_t(u,v)=
\left(\frac{1+e^{-\kappa t}}{2}\right)^{2/\kappa-d(u,v)}
\left(\frac{1-e^{-\kappa t}}{2}\right)^{d(u,v)}.
\]
We extend $K_t$ continuously to $t=0$ by setting $K_0(u,v)=\mathbf{1}_{\{u=v\}}$.
When $2/\kappa$ is an integer, this is precisely the heat kernel of the hypercube $Q_{2/\kappa}$ associated with the normalized Laplacian at time $t$ and distance $d(u,v)$.
Moreover,
\[
\lim_{t\to\infty}K_t(u,v)=2^{-2/\kappa}.
\]
For convenience, write
\[
z=\tanh\left(\frac{\kappa t}{2}\right) =\frac{1-e^{-\kappa t}}{1+e^{-\kappa t}}.
\]
Then we have 
\[
K_t(u,v)=\frac{z^{d(u,v)}}{(1+z)^{2/\kappa}}\quad \text{and} \quad \frac{dz}{dt}=\frac{\kappa}{2}(1-z^2).
\]

We denote by $\Delta_u$ and $\Delta_v$ the normalized Laplacians acting on the first and second variables of $K_t(u,v)$, respectively.
More precisely,
\begin{align*}
 \Delta_u K_t(u,v)=\frac{1}{d_u}\sum_{w\sim u}\bigl(K_t(w,v)-K_t(u,v)\bigr)\quad \text{ and }\quad \Delta_v K_t(u,v)=\frac{1}{d_v}\sum_{w\sim v}\bigl(K_t(u,w)-K_t(u,v)\bigr).
\end{align*}

\begin{lemma}\label{global}
Let $G$ be a connected $C_3$-free graph of order $n$.
Suppose that $\kappa_{{LLY}}(x,y)\ge\kappa>0$ on every edge.
For all $u,v\in V(G)$ and $t>0$,
\[
 \partial_t K_t(u,v)
 \le \frac12(\Delta_u+\Delta_v)K_t(u,v).
\]
If $G$ is regular, then $n\le 2^{2/\kappa}$, with equality if and
only if $G\cong Q_d$ and $\kappa=2/d$ for some positive integer $d$.
If $G$ is irregular and $n\ge 2^{2/\kappa}$, then $\kappa\le 2/3$ and
\begin{equation}\label{min}
 \bar d>\delta+\frac{\kappa\delta^2}{2}.
\end{equation}
\end{lemma}

\begin{proof}
Fix $u,v\in V(G)$ and let $i=d(u,v)$.
We first show that
\begin{equation}\label{ends}
 \frac{|\Gamma_v^-(u)|}{d_u}
 +\frac{|\Gamma_u^-(v)|}{d_v}\ge i\kappa.
\end{equation}
For $i=0$, it is clear. 
For $i>0$, take $o=u$ and choose a shortest path $u=x_0,x_1,\cdots,x_i=v$. 
For  $0\le j<i$, let
\[
 C=\{w\in S_{j+1}:d(w,v)=i-j-1\}.
\]
Then $x_{j+1}\in C$ and $N(x_j)\cap C=\Gamma_v^-(x_j)$.
If $z_0\in\Gamma_v^-(x_{j+1})$, then
$d(z_0,v)=i-j-2$ and $d(u,z_0)=j+2$.
For every $y\in\Gamma_u^-(z_0)$, by the triangle inequality we have
\[
 i-j-1=i-d(u,y)
 \le d(y,v)
 \le 1+d(z_0,v)=i-j-1.
\]
Thus $\Gamma_u^-(z_0)\subseteq C$, which implies $ \Gamma_v^-(x_{j+1})\subseteq T(C)$.
Applying Lemma~\ref{drop} to $x_jx_{j+1}$ with this choice of $C$ gives
\[
 \frac{|\Gamma_v^-(x_{j+1})|-|\Gamma_u^-(x_{j+1})|}
      {d_{x_{j+1}}}
 \le
 \frac{|\Gamma_v^-(x_j)|-|\Gamma_u^-(x_j)|}
      {d_{x_j}}-\kappa.
\]
Since $\Gamma_u^-(u)=\Gamma_v^-(v)=\varnothing$, summing over $j=0,\cdots,i-1$ gives~\eqref{ends}.

For $t>0$, let $z=\tanh(\kappa t/2)$. 
Since
\[
 K_t(u,v)=\frac{z^i}{(1+z)^{2/\kappa}}
 \quad\text{and}\quad
 \frac{dz}{dt}=\frac{\kappa}{2}(1-z^2),
\]
we obtain
\begin{align*}
 \frac{\partial_t K_t(u,v)}{K_t(u,v)}
 &=
 \left(\frac{i}{z}-\frac{2}{\kappa(1+z)}\right)
 \frac{\kappa}{2}(1-z^2)\\
 &=\frac{i\kappa}{2}(z^{-1}-z)-(1-z).
\end{align*}
For any $w\in N(v)$, we have
\[
 \frac{K_t(u,w)}{K_t(u,v)}
 =
 \begin{cases}
 z^{-1}, & d(u,w)=i-1,\\
 1,      & d(u,w)=i,\\
 z,      & d(u,w)=i+1.
 \end{cases}
\]
It follows that
\begin{align*}
 \frac{\Delta_v K_t(u,v)}{K_t(u,v)}
 &=
 \frac{|\Gamma_u^-(v)|}{d_v}(z^{-1}-1)
 +\frac{|\Gamma_u^+(v)|}{d_v}(z-1)\\
 &=(z^{-1}-z)\frac{|\Gamma_u^-(v)|}{d_v}
 +(1-z)\frac{|\Gamma_u^0(v)|}{d_v}-(1-z).
\end{align*}
Using the analogous formula for $\Delta_u$ and
\eqref{ends}, we obtain
\begin{align}
 &\frac{(\Delta_u+\Delta_v-2\partial_t)K_t(u,v)}
 {K_t(u,v)}\notag\\
 =&(z^{-1}-z)\left(\frac{|\Gamma_v^-(u)|}{d_u}+\frac{|\Gamma_u^-(v)|}{d_v}-i\kappa\right)+(1-z)\left(\frac{|\Gamma_v^0(u)|}{d_u}+\frac{|\Gamma_u^0(v)|}{d_v}\right)\ge 0,\label{heat}
\end{align}
where the inequality follows from $0<z<1$ and~\eqref{ends}.
This proves the desired heat kernel comparison.

Multiplying \eqref{heat} by $d_ud_vK_t(u,v)$ and summing
over all ordered pairs $(u,v)\in V(G)\times V(G)$, we obtain
\begin{align*}
 \frac12\sum_{u,v}d_ud_v (\Delta_u+\Delta_v-2\partial_t)K_t(u,v)=-\frac{d}{dt}\sum_{u,v}d_ud_vK_t(u,v),
\end{align*}
where we use the identity
\[
 \sum_{u\in V(G)}d_u\Delta f(u)=0.
\]
Since
\[
 K_0(u,v)=\mathbf{1}_{\{u=v\}}
 \quad\text{and}\quad
 \lim_{t\to\infty}K_t(u,v)=2^{-2/\kappa},
\]
integrating over $[0,\infty)$ yields
\begin{equation}\label{energy}
 \sum_u d_u^2-\frac{(n\bar d)^2}{2^{2/\kappa}}
 =\frac12\int_0^\infty\sum_{u,v}d_ud_v
 (\Delta_u+\Delta_v-2\partial_t)K_t(u,v)\,\mathrm{d}t.
\end{equation}

First, suppose that $G$ is regular.
By~\eqref{heat} and~\eqref{energy}, we have
\[
 n\bar d^{\,2}\left(1-\frac{n}{2^{2/\kappa}}\right)= \sum_u d_u^2-\frac{(n\bar d)^2}{2^{2/\kappa}} \ge 0,
\]
which implies $n\le 2^{2/\kappa}$.
If equality holds, then \eqref{heat} and \eqref{energy} imply that $\Gamma_u^0(v)=\varnothing$ for any $u,v\in V(G)$.
Hence the parity of the distance from any fixed vertex gives a bipartition of $G$. 
%In particular, $G$ is $\{C_3,C_5\}$-free. 
The equality characterization follows from Theorem~\ref{C3C5}.

Then suppose that $G$ is irregular and $n\ge 2^{2/\kappa}$.
If $\kappa>2/3$, then both the maximum degree and the diameter of $G$ are at most $2/\kappa<3$ by Theorem~\ref{Bonnet-Myers} and Theorem~\ref{orig-common-neighbors}.
Since $G$ is connected and irregular, it must be the three-vertex path. 
Thus $3=n\ge 2^{2/\kappa}\ge 4$, a contradiction. 
Hence $\kappa\le 2/3$.

For any edge $uv\in E(G)$, since $G$ is triangle-free, we have
\[
 |\Gamma_u^-(v)|=|\Gamma_v^-(u)|=1
 \quad\text{and}\quad
 \Gamma_u^0(v)=\Gamma_v^0(u)=\varnothing.
\]
It follows from \eqref{heat} that
\begin{align*}
 d_ud_v(\Delta_u+\Delta_v-2\partial_t)K_t(u,v)&=d_ud_v\frac{z}{(1+z)^{2/\kappa}}(z^{-1}-z)\left(\frac1{d_u}+\frac1{d_v}-\kappa\right)\\
 &=\frac{1-z^2}{(1+z)^{2/\kappa}} (d_u+d_v-\kappa d_ud_v).
\end{align*}
Retaining only the contributions of adjacent vertices in \eqref{energy} and using $\mathrm{d}z=\frac{\kappa}{2}(1-z^2)\,\mathrm{d}t$,
we obtain
\begin{align*}
 \sum_u(d_u-\bar d)^2
 &=\sum_u d_u^2-n\bar d^{\,2}\ge \sum_u d_u^2-\frac{(n\bar d)^2}{2^{2/\kappa}}\\
 &\ge \left(\frac{2}{\kappa}\int_0^1
 \frac{\mathrm{d}z}{(1+z)^{2/\kappa}}\right)
 \sum_{uv\in E(G)}(d_u+d_v-\kappa d_ud_v).
\end{align*}
%Here the first inequality follows from $n\ge 2^{2/\kappa}$.

Since $2/\kappa\ge 3$, we have
$2^{2/\kappa-1}>2/\kappa$ and hence
\[
 \frac{2}{\kappa}\int_0^1
 \frac{\mathrm{d}z}{(1+z)^{2/\kappa}}
 =\frac{1-2^{1-2/\kappa}}{1-\kappa/2}>1.
\]
Moreover, since $\delta\le d_u\le 2/\kappa$ for every
$u\in V(G)$, we have
\begin{align*}
 \sum_{uv\in E(G)}(d_u+d_v-\kappa d_ud_v)&=
 \sum_u\left(1-\frac{\kappa d_u}{2}\right)
 \sum_{v\sim u}d_v\ge\delta\sum_u d_u\left(1-\frac{\kappa d_u}{2}\right)\\
 &\ge\delta^2\sum_u\left(1-\frac{\kappa d_u}{2}\right)=n\delta^2\left(1-\frac{\kappa\bar d}{2}\right)>0,
\end{align*}
where the last inequality follows from the irregularity of $G$.
Consequently,
\[
 \sum_u(d_u-\bar d)^2
 >n\delta^2\left(1-\frac{\kappa\bar d}{2}\right).
\]
On the other hand, by the Bhatia--Davis inequality~\cite{BD}, we have
\[
 \sum_u(d_u-\bar d)^2
 \le n\left(\frac{2}{\kappa}-\bar d\right)(\bar d-\delta).
\]
Combining the above two inequalities yields
\[
 \frac{\kappa\delta^2}{2}
 \left(\frac{2}{\kappa}-\bar d\right)
 <
 \left(\frac{2}{\kappa}-\bar d\right)(\bar d-\delta).
\]
Since $\bar d<2/\kappa$, it follows that
$\bar d>\delta+\frac{\kappa\delta^2}{2}$.
\end{proof}

%\subsection{Comparison at a fixed vertex}

Fix $o\in V(G)$. 
Then we estimate
\[
 \lim_{t\to\infty}\sum_{x\in V(G)}d_xK_t(o,x)
 =\frac{n\bar d}{2^{2/\kappa}}
\]
in terms of the degrees of $o$ and its neighbors.
For $t,\kappa>0$ and $z=\tanh(\kappa t/2)$, let
\[
 X=z^{-1}-1=\frac{2}{e^{\kappa t}-1}\quad \text{and} \quad q=\frac1{1+z}=\frac{1+X}{2+X}.
\]
As $t$ increases from $0$ to $\infty$, $X$ decreases from $\infty$ to $0$.
For $x\in S_i$, we regard $ K_t(o,x)=q^{2/\kappa}z^i$ as a function of $X$, with value $2^{-2/\kappa}$ at $X=0$ by continuity. 
Write
\[
 \mathbb E[f]=\int_0^\infty f(X)e^{-X}\,\mathrm{d}X \quad \text{and}\quad  W=1+\frac{(1-q)^2}{8q}.
\]
For $x\in N(o)$ and any integer $j\ge0$, define
\begin{equation}\label{M}
 M_j(x)\coloneq\frac{2}{\kappa}\mathbb E\left[ \frac{W(1-q)^2}{1-q^{2/(\kappa d_x)}}q^{\max\{2j/(\kappa d_o),\,4/(\kappa d_x)-2\}}\right].
\end{equation}

\begin{lemma}\label{root}
Let $G$ be a connected $C_3$-free graph of order $n$.
Suppose that $\kappa_{{LLY}}(x,y)\ge\kappa>0$ on every edge.
Suppose that $\kappa\le 2/3$.
Let \(x_0,\cdots,x_{d_o-1}\) be the neighbors of $o$.
Then we have
\begin{equation}\label{rootbound}
 \frac{n\bar d}{2^{2/\kappa}}
 \le d_o\,\mathbb E[q^{2/\kappa}]
 +\sum_{\substack{0\le j<d_o\\ d_{x_j}>1}} M_j(x_j).
\end{equation}
\end{lemma}

\begin{proof}
Note that
\[
 \frac{\mathrm{d}z}{\mathrm{d}X}=-z^2
 \quad \text{and}\quad
 \frac{\mathrm{d}q}{\mathrm{d}X}=(1-q)^2.
\]
For $x\in S_i$, differentiating with respect to $X$ gives
\[
 \frac{\mathrm{d}}{\mathrm{d}X}K_t(o,x)
 =z\left(\frac{2(1-q)}{\kappa}-i\right)K_t(o,x).
\]
Integrating the derivative of $-e^{-X}K_t(o,x)$
over $[0,\infty)$ yields
\begin{align}\label{integral identity}
 2^{-2/\kappa}=\mathbb E\left[
 \left(1+iz-\frac{2z(1-q)}{\kappa}\right)
 K_t(o,x)\right].
\end{align}
If $y\in\Gamma_o^-(x)$, then $K_t(o,x)=zK_t(o,y)$.
It follows that
\[
 K_t(o,x)=(1-q)\bigl(K_t(o,x)+K_t(o,y)\bigr).
\]
Summing over all $x\in V(G)$ and $y\in\Gamma_o^-(x)$ yields
\begin{align*}
 \sum_x|\Gamma_o^-(x)|K_t(o,x)
 &=\sum_x\sum_{y\in\Gamma_o^-(x)}K_t(o,x)\\
 &\quad=(1-q)\sum_x\sum_{y\in\Gamma_o^-(x)}
 \bigl(K_t(o,x)+K_t(o,y)\bigr)\\
 &\quad=(1-q)\sum_x|\Gamma_o^-(x)|K_t(o,x)
 +(1-q)\sum_x\sum_{y\in\Gamma_o^-(x)}K_t(o,y).
\end{align*}
Note that $y\in\Gamma_o^-(x)$ is equivalent to $x\in\Gamma_o^+(y)$.
Interchanging the order of summation, we obtain
\begin{align*}
 \sum_x\sum_{y\in\Gamma_o^-(x)}K_t(o,y)
 &=\sum_y\sum_{x\in\Gamma_o^+(y)}K_t(o,y)\\
 &=\sum_y|\Gamma_o^+(y)|K_t(o,y)\\
 &=\sum_x|\Gamma_o^+(x)|K_t(o,x).
\end{align*}
Therefore,
\begin{align*}
 \sum_x|\Gamma_o^-(x)|K_t(o,x)&=(1-q)\sum_x
 \bigl(|\Gamma_o^-(x)|+|\Gamma_o^+(x)|\bigr)K_t(o,x)\\
 &=(1-q)\sum_x
 \bigl(d_x-|\Gamma_o^0(x)|\bigr)K_t(o,x)\\
 &\le(1-q)\sum_x d_xK_t(o,x).
\end{align*}
Multiplying~\eqref{integral identity} by $d_x$ and summing over all $x\in V(G)$, we obtain
\begin{align*}
 \frac{n\bar d}{2^{2/\kappa}}
 &=\sum_x\frac{d_x}{2^{2/\kappa}}=\mathbb E\left[
 \sum_{i\ge0}\sum_{x\in S_i}
 d_x\left(1+iz-\frac{2z(1-q)}{\kappa}\right)
 K_t(o,x)\right]\\
 &=\mathbb E\left[
 \sum_{i\ge0}\sum_{x\in S_i}
 d_x(1+iz)K_t(o,x)
 -\frac{2z(1-q)}{\kappa}\sum_xd_xK_t(o,x)
 \right]\\
 &\le\mathbb E\left[
 \sum_{i\ge0}\sum_{x\in S_i}
 \left(d_x(1+iz)
 -\frac{2z}{\kappa}|\Gamma_o^-(x)|\right)
 K_t(o,x)\right]\\
 &=\mathbb E\left[
 \sum_{i\ge0}\sum_{x\in S_i}
 \left(d_x(1+iz)
 -\frac{2z}{\kappa}|\Gamma_o^-(x)|\right)
 q^{2/\kappa}z^i\right].
\end{align*}
For fixed $X$ and $A\subseteq S_i$ for $i\ge1$,
define recursively
\begin{equation}\label{rec}
 F_i(A)=\sum_{x\in A}\left[
 \frac{\kappa d_x}{2}(1+iz)-z|\Gamma_o^-(x)|
 \right]+zF_{i+1}(T(A)),
\end{equation}
initiating with $F_i=0$ beyond the last nonempty sphere.
Since $T(S_i)=S_{i+1}$, separating the term at $o$ gives
\begin{equation}\label{bound}
 \frac{n\bar d}{2^{2/\kappa}}
 \le\mathbb E\left[
 q^{2/\kappa}\left(
 d_o+\frac{2z}{\kappa}F_1(S_1)
 \right)\right].
\end{equation}

To estimate $F_1(S_1)$, for $i\ge1$ and
$x\in A\subseteq S_i$, define
\[
 \partial_xF_i(A)\coloneq F_i(A)-F_i(A\setminus\{x\}),
\]
and
\[
 b_i(x,A)\coloneq i+\frac{2\bigl(|N(x)\cap T(A)|-|\Gamma_o^-(x)|\bigr)}
 {\kappa d_x}.
\]
Fix $i,A,x$, and write $b=b_i(x,A)$ and $c=|N(x)\cap T(A)|$.
Denote the vertices of $N(x)\cap T(A)$ as $y_0,\cdots,y_{c-1}$, and set $C_0=T(A)$ and $C_{h+1}=C_h\setminus\{y_h\}$ for $0\le h<c$.
Since
\[
 C_c=T(A)\setminus N(x)=T(A\setminus\{x\}),
\]
telescoping in \eqref{rec} gives
\begin{equation}\label{grad}
 \partial_xF_i(A)
 =\frac{\kappa d_x}{2}\bigl(1+zb_i(x,A)\bigr)
 +z\sum_{h=0}^{c-1}
 \bigl(\partial_{y_h}F_{i+1}(C_h)-1\bigr).
\end{equation}
For $0\le h<c$, applying Lemma~\ref{drop} to $xy_h$ with $C=C_h$ and using $|N(x)\cap C_h|=c-h$, we obtain
\begin{align*}
 b_{i+1}(y_h,C_h) &=i+1+\frac{2\bigl(|N(y_h)\cap T(C_h)| -|\Gamma_o^-(y_h)|\bigr)} {\kappa d_{y_h}}\\
 &\le i-1+\frac{2\bigl(c-h-|\Gamma_o^-(x)|\bigr)} {\kappa d_x}\\
 &=b_i(x,A)-1-\frac{2h}{\kappa d_x}\\
 &\le b_i(x,A)-1-h<b_i(x,A).
\end{align*}

Since $G$ is finite by Theorem~\ref{Bonnet-Myers}, $b_i(x,A)$ takes only finitely many values. 
We proceed by induction over these values in increasing order to prove 
\[
 \partial_xF_i(A)\le
 \begin{cases}
  1, & b<0,\\[2pt]
  (1+\alpha z)q^{-m}, & b\ge0,
 \end{cases}
 \quad \text{where }
 m=\lfloor b\rfloor \text{ and } \alpha=b-m.
\]
The right-hand side is nondecreasing in $b$.
%, since it interpolates linearly between $q^{-m}$ and $q^{-(m+1)}$ on each interval $[m,m+1]$ with $m\ge0$.
We first consider the case where $b_i(x,A)$ attains
its minimum value. In this case, we must have $c=0$; otherwise there exists $y_0\in N(x)\cap T(A)$ such that $b_{i+1}(y_0,C_0)<b_i(x,A)$, contradicting the minimality of $b_i(x,A)$.
It follows from \eqref{grad} that
\[
 \partial_xF_i(A)=\frac{\kappa d_x}{2}(1+zb).
\]
If $b<0$, then
\[
 \partial_xF_i(A)
 \le\frac{\kappa d_x}{2}\le1.
\]
If $b\ge0$, %let $b=m+\alpha$, where $m=\lfloor b\rfloor$ and $0\le\alpha<1$, and 
then we obtain
\begin{align*}
 \partial_xF_i(A)
 &=\frac{\kappa d_x}{2}(1+zb)\le1+zb\\
 &=1+mz+\alpha z\le(1+\alpha z)(1+mz)\\
 &\le(1+\alpha z)(1+z)^m=(1+\alpha z)q^{-m},
\end{align*}
where we use Theorem~\ref{orig-common-neighbors}, Bernoulli's inequality and $q=(1+z)^{-1}$.
Thus the desired estimate holds whenever $b_i(x,A)$ attains its minimum value.

Now suppose that the desired estimate holds for all triples $(j,y,B)$ with $y\in B\subseteq S_j$ such that $ b_j(y,B)<b_i(x,A)$.
Since
\[
 b_{i+1}(y_h,C_h)
 \le b_i(x,A)-1-h<b_i(x,A)
\]
for every $0\le h<c$, the induction hypothesis applies to each $\partial_{y_h}F_{i+1}(C_h)$ in \eqref{grad}.
If $b<0$, then $ b_{i+1}(y_h,C_h)<b<0$ for every $0\le h<c$.
By the induction hypothesis,
\[
 \partial_{y_h}F_{i+1}(C_h)\le1.
\]
It follows from \eqref{grad} that
\[
 \partial_xF_i(A)
 \le\frac{\kappa d_x}{2}(1+zb)\le1.
\]
Now suppose $b\ge0$.
For $h\ge m$, we have
\[
 b_{i+1}(y_h,C_h)
 \le b-1-h
 \le\alpha-1<0.
\]
Hence the corresponding summands in \eqref{grad} are nonpositive.
For $h<m$, we have
\[
 b_{i+1}(y_h,C_h)
 \le b-1-h=(m-1-h)+\alpha.
\]
By the induction hypothesis and the monotonicity
of the bound, we obtain
\[
 \partial_{y_h}F_{i+1}(C_h)
 \le(1+\alpha z)q^{1+h-m}.
\]
Since $(1+\alpha z)q^{1+h-m}-1\ge0$ for $h<m$, we may extend the sum of these upper bounds to $h=m-1$ if necessary.
Consequently,
\begin{align*}
 \partial_xF_i(A)
 &\le 1+zb
 +z\sum_{h=0}^{m-1}
 \bigl((1+\alpha z)q^{1+h-m}-1\bigr)\\
 &=1+\alpha z
 +z(1+\alpha z)q^{1-m}
 \frac{1-q^m}{1-q}\\
 &=1+\alpha z+(1+\alpha z)(q^{-m}-1)\\
 &=(1+\alpha z)q^{-m}.
\end{align*}
This completes the induction.

To compare the above bound with $q^{-b}$,
observe that
\[
 q^\alpha(1+\alpha z)
 =q^{\alpha-1}\bigl(\alpha+(1-\alpha)q\bigr).
\]
Applying logarithmic differentiation and then integrating both sides yields
\begin{align*}
 \log\bigl(q^\alpha(1+\alpha z)\bigr)
 &=\int_q^1
 \frac{\alpha(1-\alpha)(1-s)}
 {s\bigl(\alpha+(1-\alpha)s\bigr)}
 \,\mathrm{d}s.
\end{align*}
Since
\begin{align*}
 &\alpha+(1-\alpha)s-\alpha(1-\alpha)(1+\sqrt{s})^2 =\bigl(\alpha-(1-\alpha)\sqrt{s}\bigr)^2\ge0,
\end{align*}
we obtain
\begin{align*}
 \log\bigl(q^\alpha(1+\alpha z)\bigr)
 &\le\int_q^1
 \frac{1-s}{s(1+\sqrt{s})^2}\,\mathrm{d}s\\
 &=\int_q^1
 \frac{1-\sqrt{s}}{s(1+\sqrt{s})}\,\mathrm{d}s\\
 &=\left[\log s-4\log(1+\sqrt{s})\right]_q^1\\
 &=\log\frac{(1+\sqrt q)^4}{16q}.
\end{align*}
Thus,
\begin{align*}
 q^\alpha(1+\alpha z)
 &\le\frac{(1+\sqrt q)^4}{16q}=1+\frac{(1-q)^2}{8q}
 -\frac{(1-\sqrt q)^4}{16q}\\
 &\le1+\frac{(1-q)^2}{8q}=W.
\end{align*}
Combined with the preceding estimate, we conclude that
\begin{equation}\label{ind}
 \partial_xF_i(A)\le
 \begin{cases}
  1, & b<0,\\[2pt]
  Wq^{-b}, & b\ge0.
 \end{cases}
\end{equation}

Now we remove $x_0,\cdots,x_{d_o-1}$ from $S_1$ in the given order.
At step $j$, let $x=x_j$ and $A=\{x_j,\cdots,x_{d_o-1}\}$.
Since $\Gamma_o^-(x)=\{o\}$, we have $b=1+\frac{2(c-1)}{\kappa d_x}$.
Applying Lemma~\ref{drop} to $ox$ with $C=A$ gives
\[
 \frac{c-1}{d_x}
 \le\frac{d_o-j}{d_o}-\kappa.
\]
Together with $c\le d_x-1$, this yields
\begin{equation}\label{exponent}
 \frac2\kappa-2-\frac{2(c-1)}{\kappa d_x}
 \ge\max\left\{
 \frac{2j}{\kappa d_o},
 \frac4{\kappa d_x}-2
 \right\}.
\end{equation}

For $0\le h<c$, the sharper bound in the induction step is
\[
 b-1-\frac{2h}{\kappa d_x}
 =\frac{2(c-1-h)}{\kappa d_x}\ge0.
\]
Hence \eqref{ind} gives
\[
 \partial_{y_h}F_2(C_h)
 \le Wq^{-2(c-1-h)/(\kappa d_x)}.
\]
Substituting into \eqref{grad} and reversing the order of summation, we obtain
\begin{equation}\label{first}
\begin{aligned}
 \frac{2z}{\kappa}q^{2/\kappa}\partial_xF_1(A) \le
 \frac{2(1-q)^2}{\kappa}q^{2/\kappa-2}
 \left[
 \frac{\kappa d_x}{2(1-q)}-1+
 W\sum_{h=0}^{c-1}q^{-2h/(\kappa d_x)}
 \right].
\end{aligned}
\end{equation}

If $d_x>1$, then Bernoulli's inequality gives
\[
 1-q^{2/(\kappa d_x)}
 \le\frac{2(1-q)}{\kappa d_x}.
\]
Thus
\[
 \frac{\kappa d_x}{2(1-q)}-1
 \le\frac{q^{2/(\kappa d_x)}}{1-q^{2/(\kappa d_x)}}
 =\sum_{h=-\infty}^{-1}q^{-2h/(\kappa d_x)}.
\]
Since $W\ge1$, the bracket in \eqref{first} is at most
\[
 W\sum_{h=-\infty}^{c-1}q^{-2h/(\kappa d_x)}
 =\frac{Wq^{-2(c-1)/(\kappa d_x)}}
 {1-q^{2/(\kappa d_x)}}.
\]
Therefore,
\begin{align*}
 \frac{2z}{\kappa}q^{2/\kappa}\partial_xF_1(A)&\le
 \frac{2}{\kappa}
 \frac{W(1-q)^2}{1-q^{2/(\kappa d_x)}}
 q^{2/\kappa-2-2(c-1)/(\kappa d_x)}\\
 &\quad\le
 \frac{2}{\kappa}
 \frac{W(1-q)^2}{1-q^{2/(\kappa d_x)}}
 q^{\max\{2j/(\kappa d_o),\,4/(\kappa d_x)-2\}},
\end{align*}
where the last inequality follows from \eqref{exponent}
and $0<q<1$.
Taking expectations and using \eqref{M} gives
\[
 \mathbb E\left[
 \frac{2z}{\kappa}q^{2/\kappa}
 \partial_xF_1(A)\right]\le M_j(x).
\]

If $d_x=1$, then $c=0$ and the right-hand side of \eqref{first} reduces to
\[
 \left(X+2-\frac2\kappa\right)w,
 \quad \text{where }
 w=(1-q)^2q^{2/\kappa-2}.
\]
For any positive bounded $C^1$ weight $w$
with bounded derivative, write
\[
 \mathbb E_w[f]=\frac{\mathbb E[wf]}{\mathbb E[w]}.
\]
Integrating the derivative of $Xwe^{-X}$
over $[0,\infty)$ gives
\begin{equation}\label{ibp}
 \mathbb E_w[X]
 =1+\mathbb E_w\left[\frac{Xw'}{w}\right].
\end{equation}
For the weight above, since $2/\kappa\ge3$, we have
\[
 \frac{Xw'}{w}
 =\frac{X(2/\kappa-4-2X)}{(1+X)(2+X)}
 \le\frac2\kappa-3.
\]
Thus $\mathbb E_w[X]\le\frac2\kappa-2$.
Consequently, for every $x\in N(o)$ with $d_x=1$,
we have
\begin{align*}
 \mathbb E\left[
 \frac{2z}{\kappa}q^{2/\kappa}\partial_xF_1(A)
 \right]
 &\le \mathbb E\left[
 w\left(X+2-\frac2\kappa\right)\right]\\
 &=\mathbb E[w]\left(
 \mathbb E_w[X]+2-\frac2\kappa\right)\\
 &\le0.
\end{align*}

Finally, $T(\varnothing)=\varnothing$ gives $F_1(\varnothing)=0$. 
Thus
\[
 F_1(S_1)=\sum_{j=0}^{d_o-1}
 \partial_{x_j}F_1(\{x_j,\ldots,x_{d_o-1}\}).
\]
Combining the above two cases, we obtain
\[
 \mathbb E\left[
 \frac{2z}{\kappa}q^{2/\kappa}
 \partial_{x_j}F_1(\{x_j,\ldots,x_{d_o-1}\})
 \right]
 \le
 \begin{cases}
 M_j(x_j), & d_{x_j}>1,\\[2pt]
 0, & d_{x_j}=1.
 \end{cases}
\]
By~\eqref{bound} and the linearity
of expectation, we have
\begin{align*}
 \frac{n\bar d}{2^{2/\kappa}}
 &\le \mathbb E\left[
 q^{2/\kappa}\left(
 d_o+\frac{2z}{\kappa}F_1(S_1)
 \right)\right]\\
 &=d_o\mathbb E[q^{2/\kappa}]
 +\mathbb E\left[
 \frac{2z}{\kappa}q^{2/\kappa}F_1(S_1)
 \right]\\
 &=d_o\mathbb E[q^{2/\kappa}]+\sum_{j=0}^{d_o-1}
 \mathbb E\left[
 \frac{2z}{\kappa}q^{2/\kappa}
 \partial_{x_j}F_1(\{x_j,\ldots,x_{d_o-1}\})
 \right]\\
 &\le d_o\mathbb E[q^{2/\kappa}]
 +\sum_{\substack{0\le j<d_o\\d_{x_j}>1}}
 M_j(x_j).
\end{align*}
This completes the proof.
\end{proof}

%\subsection{Bounds in terms of the degrees}

For $t\ge0$, set $\mu_t=\mathbb E[Wq^t]$.
We use these moments to bound $\sum_{j=0}^{k-1}M_j(x)$
for a fixed neighbor $x$ of $o$.

\begin{lemma}\label{sum}
For all integers $m\ge k\ge1$, we have
\begin{equation}\label{mom}
 \mathbb E\left[\frac{W}{1+q}\right]<\frac23,
 \qquad
 (m+1)\mu_m\le(k+1)\mu_k,
 \qquad
 \max\left\{1+\frac{k}{2},k\right\}\mu_k<1.
\end{equation}
Moreover, let $G$ be a connected $C_3$-free graph satisfying $\kappa_{\mathrm{LLY}}(u,v)\ge\kappa>0$ for every $uv\in E(G)$.
Fix $o\in V(G)$.
For every $x\in N(o)$ with $d_x\le4/(3\kappa)$ and every integer $k\ge1$, we have
\begin{equation}\label{prefix}
 \sum_{j=0}^{k-1}M_j(x)<d_x(1-\mu_k).
\end{equation}
\end{lemma}

\begin{proof}
We first prove \eqref{mom}.
Recall that
\[
 q(X)=\frac{1+X}{2+X},\qquad
 W=1+\frac{(1-q)^2}{8q},
 \qquad
 \mathbb E[f]=\int_0^\infty f(X)e^{-X}\,\mathrm{d}X.
\]
Since $q'=(1-q)^2$ and $q(0)=1/2$,
integration by parts gives
\begin{align*}
 \mathbb E[(1-q)^j]
 &=\int_0^\infty (1-q)^je^{-X}\,\mathrm{d}X\\
 &=2^{-j}
 -j\int_0^\infty(1-q)^{j+1}e^{-X}\,\mathrm{d}X\\
 &=2^{-j}-j\mathbb E[(1-q)^{j+1}]
\end{align*}
for every integer $j\ge1$.
Taking $j=1,2$ yields
\[
 \mathbb E[(1-q)^2]=\mathbb E[q]-\frac{1}{2}
 \quad \text{and} \quad
 \mathbb E[(1-q)^3]=\frac{3}{8}-\frac{1}{2}\mathbb E[q].
\]
Expanding the following nonnegative polynomials,
we obtain
\begin{align*}
 2\mathbb E[(1-q)(2q-1)^2]=9-14\mathbb E[q]>0 \quad \text{and} \quad 2\mathbb E[(2q-1)^3]=44\mathbb E[q]-28>0.
\end{align*}
Both inequalities are strict since $1/2<q<1$ almost everywhere on $[0,\infty)$.
Hence $ \frac7{11}<\mathbb E[q]<\frac9{14}$.

Since $1/q\le3-2q$ on $[1/2,1]$, we have
\begin{align*}
 \mu_0
 &=1+\frac18\mathbb E\left[\frac{(1-q)^2}{q}\right]\\
 &\le1+\frac18\mathbb E[(1-q)^2(3-2q)]\\
 &=1+\frac18\mathbb E[(1-q)^2+2(1-q)^3]\\
 &=\frac{33}{32}.
\end{align*}
Using 
\[
 \mathbb E[q^2]
 =\mathbb E[(1-q)^2]+2\mathbb E[q]-1
 =3\mathbb E[q]-\frac32,
\]
we obtain
\begin{align}
 \mu_1=\mathbb E[q]+\frac18\mathbb E[(1-q)^2]=\frac98\mathbb E[q]-\frac1{16}\ \text{and} \ \mu_2=\mathbb E[q^2]+\frac18\mathbb E[q(1-q)^2]=\frac{51}{16}\mathbb E[q]-\frac{103}{64}.
 \label{initial}
\end{align}
Hence
\[
 \frac{5}{8}<\mu_1<\frac{2}{3} \quad \text{and}\quad
 2\mu_1-3\mu_2=\frac{301}{64}-\frac{117}{16}\mathbb E[q]>\frac1{448}>0.
\]
On $[1/2,1]$, by direct calculation we have
\[
 \frac1{1+q}\le\frac{5-2q}{6}.
\]
It follows that
\[
 \mathbb E\left[\frac{W}{1+q}\right]
 \le\frac{5\mu_0-2\mu_1}{6}
 <\frac23.
\]

For $t\ge0$, let $w=Wq^t$ and recall that
\[
 \mathbb E_w[f]=\frac{\mathbb E[wf]}{\mathbb E[w]}.
\]
Since $W$ is a decreasing function of $X$, we have
\[
 \frac{w'}{w}
 =\frac{W'}{W}+t\frac{q'}{q}
 \le t\frac{q'}{q}
 =\frac{t}{(1+X)(2+X)}.
\]
By integration by parts, we obtain
\begin{align*}
 \mathbb E_w[X]
 &=1+\mathbb E_w\left[\frac{Xw'}{w}\right]\\
 &\le1+t\,\mathbb E_w\left[
 \frac{X}{(1+X)(2+X)}\right]\\
 &\le1+\frac{t}{5},
\end{align*}
where the last inequality follows from
\[
 (1+X)(2+X)-5X=(X-1)^2+1>0.
\]
By Jensen's inequality, we have
\begin{equation}\label{tilt}
 \mathbb E_w[1-q]
 =\mathbb E_w\left[\frac1{2+X}\right]
 \ge\frac1{2+\mathbb E_w[X]}
 \ge\frac1{3+t/5}.
\end{equation}

Taking $t=j$ in \eqref{tilt}, we obtain
\begin{align*}
 \frac{\mu_{j+1}}{\mu_j}=\frac{\mathbb E[Wq^{j+1}]}{\mathbb E[Wq^j]}=\mathbb E_w[q]=1-\mathbb E_w[1-q]\le1-\frac1{3+j/5}.
\end{align*}
Note that
\[
 1-\frac1{3+j/5}
 \le\frac{j+1}{j+2}
 \quad \text{for } j\ge2 \qquad \text{and}\qquad
 1-\frac1{3+j/5}
 \le\frac{j}{j+1}
 \quad \text{for } j\ge3.
\]
So
\[
 (j+2)\mu_{j+1}\le(j+1)\mu_j
\quad \text{for } j\ge2 \qquad \text{and}\qquad
 (j+1)\mu_{j+1}\le j\mu_j
 \quad \text{for } j\ge3.
\]
Together with $3\mu_2<2\mu_1$, this implies that $(m+1)\mu_m\le(k+1)\mu_k$ for $m\ge k\ge1$.
Moreover, since $\mu_1<2/3$ and $\mu_2<4/9$, we have $\frac32\mu_1<1$ and $2\mu_2<\frac89<1$.
For $k\ge3$, we obtain
\[
 k\mu_k
 \le3\mu_3
 \le\frac{36}{17}\mu_2
 <\frac{16}{17}<1.
\]
Hence
\[
 \max\left\{1+\frac{k}{2},k\right\}\mu_k<1
\]
for every integer $k\ge1$.
This completes the proof of \eqref{mom}.

It suffices to prove \eqref{prefix}.
By Theorem~\ref{orig-common-neighbors}, we have $d_o\le2/\kappa$.
Let $b=\frac4{\kappa d_x}-2\ge1$,
where the inequality follows from
$d_x\le4/(3\kappa)$.
For every $s\ge1$, the arithmetic--geometric mean inequality gives
\begin{align*}
 1-q^s
 &=\frac{s}{2}\int_q^1
 \bigl(u^{s-1}+(1+q-u)^{s-1}\bigr)\,\mathrm{d}u\\
 &\ge s\int_q^1
 \bigl(u(1+q-u)\bigr)^{(s-1)/2}\,\mathrm{d}u\\
 &\ge s(1-q)q^{(s-1)/2},
\end{align*}
where the last inequality follows from $u(1+q-u)-q=(u-q)(1-u)\ge0$ for $q\le u\le1$.

Taking $s=2/(\kappa d_x)\ge3/2$, we have $\frac{s-1}{2}=\frac b4$.
Since $d_o\le2/\kappa$, we also have $\frac{2j}{\kappa d_o}\ge j$.
Thus, by the definition of $M_j(x)$ and  $0<q<1$, we obtain
\begin{align*}
 \frac{M_j(x)}{d_x}
 &=\mathbb E\left[
 \frac{sW(1-q)^2}{1-q^s}
 q^{\max\{2j/(\kappa d_o),b\}}\right]\\
 &\le\mathbb E\left[
 W(1-q)q^{\max\{j,b\}-(s-1)/2}\right]\\
 &=\mathbb E\left[
 W(1-q)q^{\max\{j,b\}-b/4}\right].
\end{align*}
Summing over $0\le j<k$ gives
\[
 \frac1{d_x}\sum_{j=0}^{k-1}M_j(x)
 \le\sum_{j=0}^{k-1}\mathbb E\left[
 W(1-q)q^{\max\{j,b\}-b/4}\right].
\]
For $b\ge k$, all exponents on the right-hand side are equal to $3b/4$.
Hence the right-hand side decreases with $b$.
On each interval $[r,r+1]\subseteq[1,k]$ with integer $r$, the exponents $\max\{j,b\}-b/4$ are affine functions of $b$.
Since $t\mapsto q^t$ is convex, the right-hand side is convex on each such interval and attains its maximum at an endpoint.
Thus it suffices to consider integers $b=r$ with $1\le r\le k$.

For such $r$, 
\begin{align*}
 \sum_{j=0}^{k-1}(1-q)q^{\max\{j,r\}-r/4}
 &=r(1-q)q^{3r/4}+\sum_{j=r}^{k-1}(1-q)q^{j-r/4}\\
 &=r(1-q)q^{3r/4}+q^{3r/4}-q^{k-r/4}\\
 &=\bigl(1+r(1-q)\bigr)q^{3r/4}-q^{k-r/4}.
\end{align*}
Since $\mathbb E[Wq^{k-r/4}]=\mu_{k-r/4}\ge\mu_k$, it remains to show that
\[
 \mathbb E\left[
 W\bigl(1+r(1-q)\bigr)q^{3r/4}\right]<1
\]
for every integer $r\ge1$.

We first show that this expectation decreases with $r$.
By the concavity of $q^{3/4}$, we have
\[
 q^{3/4}\le1-\frac34(1-q).
\]
Thus,
\begin{align*}
 \bigl(1+(r+1)(1-q)\bigr)q^{3/4}-\bigl(1+r(1-q)\bigr)
 &\le\bigl(1+(r+1)(1-q)\bigr)\left(1-\frac34(1-q)\right)-\bigl(1+r(1-q)\bigr)\\
 &=\frac{1-q}{4}\bigl(1-3(r+1)(1-q)\bigr).
\end{align*}
Taking $t=3r/4$, so that $w=Wq^{3r/4}$,
and applying Jensen's inequality, we obtain
\[
 \mathbb E_w[(1-q)^2]
 \ge\bigl(\mathbb E_w[1-q]\bigr)^2.
\]
It follows from \eqref{tilt} that
\[
 \mathbb E_w[1-q]
 \ge\frac1{3+3r/20}
 >\frac1{3(r+1)}.
\]
Therefore,
\begin{align*}
 &\mathbb E\left[W\bigl(1+(r+1)(1-q)\bigr)q^{3(r+1)/4}\right]-
 \mathbb E\left[W\bigl(1+r(1-q)\bigr)q^{3r/4}\right]\\
 &\le\frac14\mathbb E\left[w(1-q)\bigl(1-3(r+1)(1-q)\bigr)\right]\\
 &=\frac{\mathbb E[w]}4
 \left(\mathbb E_w[1-q]-3(r+1)\mathbb E_w[(1-q)^2]\right)\\
 &\le\frac{\mathbb E[w]}4
 \mathbb E_w[1-q]
 \left(1-3(r+1)\mathbb E_w[1-q]\right)\\
 &<0.
\end{align*}
Thus, for every integer $r\ge1$,
\[
 \mathbb E\left[
 W\bigl(1+r(1-q)\bigr)q^{3r/4}
 \right]
 \le\mathbb E[W(2-q)q^{3/4}].
\]
So we only need to consider $r=1$.
Using $\mu_0\le33/32$, $\mathbb E[q]>7/11$
and \eqref{initial}, we obtain
\begin{align*}
 2\mu_0-\mu_1\le\frac{17}{8}-\frac98\mathbb E[q]
 <\frac{17}{12} \quad \text{and} \quad 2\mu_1-\mu_2=\frac{95}{64}-\frac{15}{16}\mathbb E[q]<\frac89.
\end{align*}
By H\"older's inequality, we have
\begin{align*}
 \mathbb E[W(2-q)q^{3/4}]
 &=\mathbb E\left[
 (W(2-q))^{1/4}(W(2-q)q)^{3/4}
 \right]\\
 &\le\bigl(\mathbb E[W(2-q)]\bigr)^{1/4}
 \bigl(\mathbb E[W(2-q)q]\bigr)^{3/4}\\
 &=(2\mu_0-\mu_1)^{1/4}
 (2\mu_1-\mu_2)^{3/4}.
\end{align*}
Thus
\[
 \bigl(\mathbb E[W(2-q)q^{3/4}]\bigr)^4
 <\frac{17}{12}\left(\frac89\right)^3
 =\frac{2176}{2187}<1.
\]
Consequently,
\[
 \frac1{d_x}\sum_{j=0}^{k-1}M_j(x)
 <1-\mu_k,
\]
which proves \eqref{prefix}.
\end{proof}
Then we combine Lemmas~\ref{root} and~\ref{sum} to derive two upper bounds for $n\bar d/2^{2/\kappa}$.
The first depends only on $d_o$ and $\kappa$, while the second also takes into account the degrees of the vertices in a subset $B\subseteq N(o)$.
The key observation is that \eqref{rootbound} holds for every enumeration of $N(o)$. 
By placing the vertices of $B$ in the first $k=|B|$ positions and averaging over all their permutations, we can apply \eqref{prefix} to each nonleaf in $B$. 
Moreover, the presence of leaves in $B$ yields a sharper estimate for the remaining neighbors of $o$.

\begin{lemma}\label{neighborhood}
Let $G$ be a connected $C_3$-free graph of order $n$ with average degree $\bar d$. 
Suppose that $0<\kappa\le 2/3$ and $\kappa_{\mathrm{LLY}}(u,v)\ge\kappa$ for every $uv\in E(G)$.
Then, for every $o\in V(G)$,
\begin{equation}\label{rough}
 \frac{n\bar d}{2^{2/\kappa}}
 <\frac43\max\left\{d_o,\frac1\kappa\right\}.
\end{equation}
Moreover, let $B\subseteq N(o)$ consist of $k\ge1$ vertices,
exactly $\ell$ of which are leaves. If $d_x\le 4/(3\kappa)$
for every $x\in B$, then
\begin{equation}\label{avg}
 \frac{n\bar d}{2^{2/\kappa}}
 \le \frac{1-\mu_k}{k}
      \sum_{\substack{x\in B\\ d_x>1}}d_x
    +\frac{k+1}{k+1+\ell}(d_o+\ell)\mu_k.
\end{equation}
The inequality in \eqref{avg} is strict if $B$ contains a vertex
of degree at least two.
\end{lemma}

\begin{proof}
Fix $o\in V(G)$. 
Recall that $d_v\le 2/\kappa$ for every $v\in V(G)$ by Theorem~\ref{orig-common-neighbors}.
Set $s=2/(\kappa d_o)\ge1$ and, for each integer $j\ge0$, let
\[
 a_j=\frac2\kappa\,\mathbb E\bigl[W(1-q)q^{sj}\bigr].
\]
Since $2/(\kappa d_x)\ge1$ and $0<q<1$, it follows from \eqref{M}
that, for every $x\in N(o)$,
\begin{equation}\label{neighbor-majorant}
 M_j(x)
 \le\frac2\kappa\,\mathbb E\left[
 W(1-q)q^{sj}\frac{1-q}{1-q^{2/(\kappa d_x)}}\right]
 \le a_j.
\end{equation}
Since $W(1-q)q^{sj}\ge0$ for every $j\ge0$, Tonelli's theorem and the geometric series formula give
\begin{equation}\label{tail}
\begin{aligned}
 \sum_{j=m}^{\infty}a_j=\frac{2}{\kappa}\mathbb E\left[W(1-q)\sum_{j=m}^{\infty}q^{sj}\right]=\frac{2}{\kappa}\mathbb E\left[\frac{W(1-q)q^{sm}}{1-q^s}\right]
\end{aligned}
\end{equation}
for $m=0,1,\cdots$.
Since $1-q^s\le s(1-q)$, $W\ge1$ and $sd_o=2/\kappa$, taking
$m=d_o$ yields
\[
 \sum_{j=d_o}^{\infty}a_j
 \ge d_o\,\mathbb E[Wq^{2/\kappa}]
 \ge d_o\,\mathbb E[q^{2/\kappa}].
\]
Thus \eqref{rootbound} and \eqref{neighbor-majorant} give
\[
 \frac{n\bar d}{2^{2/\kappa}}
 \le d_o\,\mathbb E[q^{2/\kappa}]+\sum_{j=0}^{d_o-1}a_j
 \le\sum_{j=0}^{\infty}a_j.
\]
The function $t\mapsto 1-q^t$ is increasing and concave on
$[0,\infty)$ and vanishes at $0$. Hence
\[
 1-q^s\ge\min\{1,s/2\}(1-q^2).
\]
Using \eqref{tail} with $m=0$ and then \eqref{mom}, we have
\[
 \frac{n\bar d}{2^{2/\kappa}}
 \le 2\max\left\{d_o,\frac1\kappa\right\}
     \mathbb E\left[\frac{W}{1+q}\right]
 <\frac43\max\left\{d_o,\frac1\kappa\right\}.
\]
This proves \eqref{rough}.

It suffices to prove \eqref{avg}.
Denote $B=\{x_0,\ldots,x_{k-1}\}$. 
We first estimate the terms in~\eqref{rootbound} corresponding to $o$ and $N(o)\setminus B$.
Since
\[
 1-q^s=s\int_q^1 u^{s-1}\,\mathrm{d}u
 \ge s(1-q)q^{s-1},
\]
it follows from \eqref{tail} and $1+s(k-1)\ge k$ that
\begin{equation}\label{remaining-tail}
 d_o\,\mathbb E[q^{2/\kappa}]+\sum_{j=k}^{d_o-1}a_j
 \le\sum_{j=k}^{\infty}a_j
 \le d_o\,\mathbb E[Wq^{1+s(k-1)}]
 \le d_o\mu_k.
\end{equation}

To account for the $\ell$ leaves in $B$, define $f$ on $V(G)$ by
\[
 f(z)=
 \begin{cases}
 -1, & z\in B \text{ and } d_z=1,\\
 d(o,z), & \text{otherwise}.
 \end{cases}
\]
Each of these leaves is adjacent only to $o$, where $f(o)=0$.
Thus $f$ changes by at most one along every edge and is $1$-Lipschitz. For $x\in N(o)\setminus B$, we have $f(x)=1$.
Since $G$ is triangle-free, every vertex in $N(x)\setminus\{o\}$ is at distance two from $o$. 
By Theorem~\ref{Curvature via the Laplacian}, we have
\[
 \kappa\le\Delta f(o)-\Delta f(x)
 =\left(1-\frac{2\ell}{d_o}\right)
  -\left(1-\frac2{d_x}\right)
 =\frac2{d_x}-\frac{2\ell}{d_o}.
\]
Hence $2/(\kappa d_x)\ge1+s\ell\ge1+\ell$. 
Since $q\ge1/2$, $2^\ell\ge1+\ell$ and $\ell\le k$, we have
\[
 \frac{1-q^{2/(\kappa d_x)}}{1-q}
 \ge\sum_{h=0}^{\ell}q^h
 \ge 2-2^{-\ell}
 \ge 1+\frac{\ell}{\ell+1}
 \ge 1+\frac{\ell}{k+1}.
\]
By the first inequality in \eqref{neighbor-majorant}, this gives
\[
 \left(1+\frac{\ell}{k+1}\right)M_j(x)\le a_j \quad \text{for } x\in N(o)\setminus B.
\]
Moreover, $2/\kappa\ge d_o\ge k$ and \eqref{mom} imply
\[
 d_o\,\mathbb E[q^{2/\kappa}]
 \le d_o\mu_{d_o}\le(k+1)\mu_k.
\]
The factor $1+\ell/(k+1)$ applies to the terms $M_j(x_j)$.
Separating out the extra term at $o$, we obtain from~\eqref{remaining-tail} that
\begin{align*}
 \left(1+\frac{\ell}{k+1}\right)
 \left(d_o\,\mathbb E[q^{2/\kappa}]
 +\sum_{\substack{k\le j<d_o\\ d_{x_j}>1}}M_j(x_j)\right)&\le d_o\,\mathbb E[q^{2/\kappa}]
 +\sum_{j=k}^{d_o-1}a_j
 +\frac{\ell}{k+1}d_o\,\mathbb E[q^{2/\kappa}]\\
 &\le d_o\mu_k+\ell\mu_k
 =(d_o+\ell)\mu_k.
\end{align*}
This also holds for $k=d_o$  when the sum is empty.

Finally, since \eqref{rootbound} holds for every enumeration of $N(o)$, we may fix the order of $N(o)\setminus B$ and average \eqref{rootbound} over all $k!$ permutations of $B$.
For each fixed $x\in B$ and $0\le j<k$, there are exactly $(k-1)!$ permutations in which $x$ occupies position $j$, since the remaining $k-1$ vertices can be ordered arbitrarily.
Consequently, the average of the terms corresponding to $B$ is
\begin{align*}
 \frac{(k-1)!}{k!}
 \sum_{\substack{x\in B\\d_x>1}}
 \sum_{j=0}^{k-1}M_j(x)=
 \frac1k\sum_{\substack{x\in B\\d_x>1}}
 \sum_{j=0}^{k-1}M_j(x)\le
 \frac{1-\mu_k}{k}
 \sum_{\substack{x\in B\\d_x>1}}d_x,
\end{align*}
where the last inequality follows from \eqref{prefix},
since $d_x\le 4/(3\kappa)$ for every $x\in B$.
Moreover, this inequality is strict if $B$ contains at least
one vertex of degree greater than one.

Combining this estimate with the preceding bound for $o$
and $N(o)\setminus B$, we obtain
\[
 \frac{n\bar d}{2^{2/\kappa}}
 \le
 \frac{1-\mu_k}{k}
 \sum_{\substack{x\in B\\d_x>1}}d_x
 +\frac{k+1}{k+1+\ell}(d_o+\ell)\mu_k,
\]
with strict inequality whenever $B$ contains a nonleaf.
This completes the proof.
\end{proof}

\begin{proof}[Proof of Theorem~\ref{main}]
By Lemma~\ref{global}, it remains to exclude an irregular graph with $n\ge2^{2/\kappa}$. 
Suppose that such a graph exists, then we have $\kappa\le2/3$.
Applying \eq{rough} at a vertex of minimum degree and using \eq{min}, we obtain
\[
     \delta+\frac{\kappa\delta^2}{2}<\bar d   <\frac43\max\{\delta,1/\kappa\}.
\]
If $\delta\ge1/\kappa$, the left side is at least $3\delta/2$, a contradiction. 
Thus $\bar d<4/(3\kappa)$.

We claim that no edge $ox$ can have $d_o,d_x\le\bar d$. 
WLOG, assume that $d_x>1$.
Taking $B=\{x\}$ in \eq{avg} gives $\bar d<(1-\mu_1)d_x+\mu_1d_o\le\bar d$, a contradiction.

Since $\sum_{x\in V(G)}(d_x-\bar d)=0$, we have
\[
 \sum_{\substack{v\in V(G)\\d_v>\bar d}}(d_v-\bar d)
 =
 \sum_{\substack{x\in V(G)\\d_x<\bar d}}(\bar d-d_x).
\]
Since no two vertices of degree at most $\bar d$ are adjacent, for every vertex $x$ with $d_x<\bar d$, all its neighbors have degree greater than $\bar d$.
Reversing the order of summation, we obtain
\begin{align*}
 \sum_{\substack{v\in V(G)\\d_v>\bar d}}(d_v-\bar d)=\sum_{\substack{x\in V(G)\\d_x<\bar d}}\sum_{v\in N(x)}\frac{\bar d-d_x}{d_x}=\sum_{\substack{v\in V(G)\\d_v>\bar d}}\sum_{\substack{x\in N(v)\\d_x<\bar d}}\frac{\bar d-d_x}{d_x}.
\end{align*}
Since $G$ is irregular, there exists at least one vertex
of degree greater than $\bar d$. Thus, by averaging, there
exists a vertex $o$ with $d_o>\bar d$ such that
\begin{equation}\label{balance}
 d_o-\bar d
 \le \sum_{x\in B}\frac{\bar d-d_x}{d_x} \quad \text{with }
 B=\{x\in N(o):d_x<\bar d\}.
\end{equation}
In particular, $B\neq\varnothing$.

Let $k=|B|\ge1$, let $\ell$ count the leaves in $B$, and let
\[
       \varepsilon=\bar d-\frac1k\sum_{\substack{x\in B\\d_x>1}}d_x .
\]
Then $\varepsilon>0$ and $k\varepsilon\ge\ell\bar d$.
Using $d_x\ge2$ for the nonleaves in \eq{balance} gives
\[
 d_o-\bar d\le\ell(\bar d-1)+\frac{k\varepsilon-\ell\bar d}{2} \quad \text{and} \quad 2(d_o+\ell)\le(2+\ell)\bar d+k\varepsilon .
\]
Moreover, we obtain
\begin{align*}
 \frac{k+1}{k+1+\ell}(d_o+\ell)-\bar d
 &\le \frac{(k+1)((2+\ell)\bar d+k\varepsilon)}
 {2(k+1+\ell)}-\bar d\\
 &=\frac{k(k+1)\varepsilon+(k-1)\ell\bar d}
 {2(k+1+\ell)}.
\end{align*}
If $\ell=0$, the last expression equals $k\varepsilon/2$.
If $\ell\ge1$, by using $\ell\bar d\le k\varepsilon$, we have
\begin{align*}
 \frac{k(k+1)\varepsilon+(k-1)\ell\bar d}
 {2(k+1+\ell)}
 &\le \frac{k(k+1)\varepsilon+k(k-1)\varepsilon}{2(k+2)}=\frac{k^2}{k+2}\varepsilon\\
 &=\left(\frac{2}{k+2}\cdot\frac{k}{2}
 +\frac{k}{k+2}\cdot(k-1)\right)\varepsilon\\
 &\le\max\left\{\frac{k}{2},k-1\right\}\varepsilon.
\end{align*}
Thus, in either case,
\[
 \frac{k+1}{k+1+\ell}(d_o+\ell)
 \le\bar d+\max\left\{\frac{k}{2},k-1\right\}\varepsilon.
\]
By the definition of $\varepsilon$, we have
\[
 \frac1k\sum_{\substack{x\in B\\d_x>1}}d_x
 =\bar d-\varepsilon.
\]
Substituting these estimates into \eqref{avg} and using
$n\ge 2^{2/\kappa}$, we obtain
\begin{align*}
 \bar d
 &\le\frac{n\bar d}{2^{2/\kappa}}\le(1-\mu_k)(\bar d-\varepsilon)
 +\mu_k\left(\bar d+
 \max\left\{\frac{k}{2},k-1\right\}\varepsilon\right)\\
 &=\bar d-\varepsilon
 \left(1-\max\left\{1+\frac{k}{2},k\right\}\mu_k\right)\\
 &<\bar d,
\end{align*}
where the last inequality follows from $\varepsilon>0$ and \eqref{mom}. 
This contradiction completes the proof.
\end{proof}

\noindent\textbf{AI assistance statement:} 
The author used AI-assisted tools to develop the proof strategy around the heat kernel.

\section*{Acknowledgement}
 The author is  grateful to   Shiping Liu and Chiyu Zhou for the discussions on this problem over the past two years.

\end{document}